\documentclass[reqno]{amsart}
\usepackage{amssymb}
\usepackage{amsmath}
\usepackage{amsthm}
\usepackage[usenames]{color}
\usepackage{graphicx}
\usepackage{cite}
\usepackage{bbm}
\allowdisplaybreaks[4]

\usepackage[hidelinks]{hyperref}
\usepackage[margin=1.1in]{geometry} 
\usepackage{marginnote}

\usepackage{color}

\newtheorem{thm}{Theorem}[section]

\newtheorem{lem}[thm]{Lemma}
\newtheorem{prop}{Proposition}[section]
\newtheorem{rem}{Remark}[section]

\numberwithin{equation}{section}

\newcommand{\al}{\alpha}

\newcommand{\vertiii}[1]{{\left\vert\kern-0.25ex\left\vert\kern-0.25ex\left\vert #1
		\right\vert\kern-0.25ex\right\vert\kern-0.25ex\right\vert}}

\makeatletter
\@namedef{subjclassname@2020}{%
	\textup{2020} Mathematics Subject Classification}
\makeatother

\begin{document}

\title[the inhomogeneous  NS-VFP equations with bounded density] 
{Global unique solvability of the inhomogeneous Navier-Stokes-Vlasov-Fokker-Planck equations with bounded density}

\author[J. Ni]{Jinkai Ni$^*$}  \thanks{$^*$\! Corresponding author}
\address[JKN]{Department of Applied Mathematics, The Hong Kong Polytechnic University, Hong Kong}
\email{jinkaini123@gmail.com}

\begin{abstract}
In this paper, we investigate the three-dimensional inhomogeneous incompressible Navier-Stokes-Vlasov-Fokker-Planck (NS-VFP) system with initial density $\rho_0$ bounded above and bounded away from zero, allowing for discontinuities and large density variations.  
We establish the global existence and uniqueness of strong solutions around a global Maxwellian, provided that the initial   velocity $u_0$ and the initial  perturbation $f_0$ are sufficiently small in the Sobolev spaces $H^1$ and $L_{\xi}^2(H_x^2)$, respectively. 
Time-weighted estimates and a Lagrangian approach are used in the proof. To the best of our knowledge, this is the first result concerning the global strong solutions to the incompressible NS-VFP system with only bounded, discontinuous, and nonnegative density.
\end{abstract}

\date{\today}
	
\subjclass[2020]{35Q30, 35Q84, 35A01, 35A02}

\keywords{Incompressible Navier–Stokes equations,  Vlasov-Fokker-Planck equation, global strong solutions, uniqueness, Lagrangian coordinates}
\maketitle
\thispagestyle{empty}

\section{Introduction}
\subsection{The model}
In this paper, we investigate the global existence and uniqueness of solutions to the following three-dimensional incompressible inhomogeneous Navier-Stokes-Vlasov-Fokker-Planck (NS-VFP) system, where the initial density belongs to $L^\infty(\mathbb R^3)$ and admits a positive lower bound:
\begin{equation}\label{I1}
\left\{\begin{aligned}
& \rho_{t}+\mathrm{div}(\rho u)=0,  \\
& (\rho u)_{t}+\mathrm{div}(\rho u\otimes u)-\mu\Delta u+\nabla P =\int_{\mathbb{R}^{3}}(\xi-u)F \,{\rm d}\xi, \\
&\mathrm{div}\,u=0,  \\
&F_{t}+\xi\cdot\nabla F=\mathrm{div}_{\xi}[(\xi-u)F+\nabla_{\xi}F],  
 \end{aligned}
 \right.
\end{equation}
where $\rho(t,x)>0$ denotes the fluid density, $u(t,x)\in\mathbb{R}^{3}$ the fluid velocity, and $P(t,x)$ the fluid pressure. For the particles, $F(t,x,\xi)\geq0$ represents their distribution function defined on the phase space $\mathbb{R}^{3}_{x}\times\mathbb{R}^{3}_{\xi}$.
Let $\mu > 0$ denote the viscosity coefficient, and without loss of generality, we set $\mu=1$ throughout this paper.
The initial data $(\rho_0,u_0,F_0)$ are prescribed to satisfy the compatibility condition
\begin{align}\label{I2}
{\rm div}\,u_0=0.   
\end{align}
In addition, momentum is exchanged between the fluid and particles via a frictional force that is proportional to their relative velocity $\xi-u$ (cf. \cite{WF-th-1985,CP-SIAM-1983}).

In order to study solutions near the stationary states with $F = M$, $u = 0$, and an arbitrary time-independent, positive, bounded fluid density, we introduce the perturbation $f$ through $F = M  + \sqrt{M} f$, where  
\begin{align*}  
M = M(\xi) = \frac{1}{(2\pi)^{\frac{3}{2}}} \exp\left\{-\frac{|\xi|^2}{2}\right\} 
\end{align*}  
is the normalized Maxwellian distribution with unit particle density, zero bulk velocity, and unit temperature.
Then the system \eqref{I1} can be rewritten as
\begin{equation}\label{I4}
\left\{\begin{aligned}
&\rho_{t}+\nabla\rho\cdot u=0,  \\
&\rho( u_{t}+u\cdot\nabla u)- \Delta u+ \nabla P= b-u-au, \\
&\mathrm{div}\,u=0,  \\
& f_{t}+\xi\cdot\nabla f+u\cdot\nabla_{\xi}f-{\frac{1}{2}}u\cdot \xi f-u\cdot \xi \sqrt{M}=\mathcal{L}f, 
 \end{aligned}
 \right.
\end{equation}
with the initial data
\begin{align}\label{I5}
(\rho,u,f)|_{t=0}=(\rho_0(x),u_0(x),f_0(x,\xi))=\left(\rho_0(x),u_0(x),\frac{F_0(x,\xi)-M}{\sqrt{M}}\right).    
\end{align}
Here, in \eqref{I4}$_4$, $\mathcal{L}$ is the linearized Fokker-Planck operator defined by
\begin{align*}
\mathcal{L}f=\frac{1}{\sqrt{M}}\mathrm{div}_{\xi}
\left[M\nabla_{\xi}\left(\frac{f}{\sqrt{M}}\right)\right]=\Delta_{\xi}f+\frac{3}{2}f-\frac{|\xi|^{2}}{4}f,
\end{align*}
Besides, $a = a^f$ and $b = b^f$ denote the macroscopic components of $f$, which are defined as  
\begin{align*}  
a = a^f(t, x) = \int_{\mathbb{R}^3} \sqrt{M} f(t, x, \xi)  \,\mathrm{d}\xi, \quad  
b = b^f(t, x) = \int_{\mathbb{R}^3} \xi \sqrt{M} f(t, x, \xi) \,  \mathrm{d}\xi.  
\end{align*}

\subsection{Previous works}
There exists a large body of literature focusing on the Cauchy problem and the large-time behavior of coupled kinetic–fluid systems.
When the density $\rho$ is a  constant, the system \eqref{I1} reduces to the so-called incompressible homogeneous NS-VFP system. Hamdache \cite{Hk-jjiam-1998} first established the global existence and large-time behavior of solutions for the Vlasov-Stokes system in a bounded domain. 
Later, Goudon, He, Moussa and Zhang \cite{GHMZ-siamj-2009} established global classical solutions near equilibrium for the incompressible NS-VFP system on a torus $\mathbb T^3$ and studied their regularity and exponential convergence to equilibrium. Carrillo, Duan and Moussa \cite{CDM-krm-2011} treated the corresponding incompressible Euler-VFP system and proved the existence of global classical solutions, together with algebraic decay in the whole space $\mathbb R^3$ and exponential decay on $\mathbb T^3$.  For bounded domains, Li, Liu and Yang \cite{LLY22} obtained global strong solutions and exponential convergence to equilibrium for the incompressible NS-VFP system with the Maxwell boundary condition imposed on the particle distribution.
More recently, Li, the author in this paper and Zhang \cite{LNZ-2026-arxiv} justified the low Mach number limit from the compressible Euler-VFP system to the incompressible Euler-VFP system, with a global-in-time $H^2$ convergence rate derived for well-prepared initial data.

In comparison, fewer results are available for inhomogeneous incompressible NS/Euler-VFP systems. 
This is because the transport equation \eqref{I1}$_1$ does not provide any dissipation mechanism for the density $\rho$, and its appearance as a variable coefficient in the momentum equation \eqref{I1}$_2$ complicates the a priori estimates for the pressure gradient $\nabla P$ and the particle relative velocity $\xi-u$; we refer readers to the related works in \cite{JLN-2025-JMP,LNW-SAPM-2025}. 
For the related NS-Vlasov system without velocity diffusion, Wang and Yu \cite{Wang-Yu2015} constructed global weak solutions in a three-dimensional bounded domain. 
Su and Yao \cite{SY-20} rigorously investigated the hydrodynamic limits for the inhomogeneous incompressible NS--VFP system in both two- and three-dimensional bounded domains. 
Subsequently, Li, the author in this paper, Shou and Wang \cite{LNSW-2025-arxiv} established global well-posedness near the equilibrium state and derived estimates that are uniform with respect to the viscosity coefficient for the inhomogeneous incompressible NS-VFP system with a density-dependent friction force, and further justified the global-in-time inviscid limit to the corresponding Euler-VFP system.
For the incompressible inhomogeneous fluid-particle model that accounts for both momentum and energy exchanges, Li, the author in this paper and Xin \cite{LNX-2026} studied the stability and asymptotic limits of the system.

For compressible Euler/NS--VFP systems, global existence and
large-time behavior near equilibrium have been studied in
\cite{DL-KRM-2013,LMW-SIAM-2017}. Recent developments include global strong solutions and decay estimates for models with   density-dependent friction \cite{LNW-ArXiv-2025},
as well as uniform estimates and global-in-time inviscid limits
\cite{LNW-2026} and combined vanishing viscosity and heat
conductivity limits \cite{{LNX-arxiv}}.

For the incompressible inhomogeneous NS-VFP system \eqref{I1}, Jiang, Li, and the present author \cite{JLN-2025-JMP} proved the global existence of classical solutions near a constant equilibrium. However, these global solutions require the initial datum $\rho_0 - 1$ to be small in the $H^3$ norm and to satisfy $\rho_0 - 1 \in L^1(\mathbb{R}^3)$. For the uncoupled fluid equations, Paicu, Zhang, and Zhang \cite{PZZ-CPDE-2013} obtained global unique solvability for small initial velocities and for initial densities that are bounded above and bounded away from zero in $\mathbb{R}^3$, by using a Lagrangian approach to establish uniqueness. Motivated by their work, we consider \eqref{I1} with only bounded, discontinuous initial density, without requiring small density variations.

Our main result is as follows.

\subsection{Main result}
\begin{thm}\label{T1.1}
Let \eqref{I2} and $F_0=M+\sqrt{M}f_0\geq 0$ hold.
Assume that the initial data $(\rho_0,u_0,f_0)$ satisfying
\begin{align}\label{G1.5}
0<c_0\leq\rho_0(x)\leq  C_0<+\infty,    
\end{align}
$u_0\in H^1(\mathbb R^3)$, and $f_0\in L_{\xi}^2(H^2)$. There exists a constant $\varepsilon_0>0$, depending only on $c_0,C_0$, such that if
\begin{align}\label{G1.6}
 E_0:=\|u_0\|_{H^1}^2+\|f_0\|_{L_{\xi}^2(H^2)}^2\le\varepsilon_0^2,
\end{align}
then the system \eqref{I4} admits a unique global strong solution $(\rho, u, f)$ satisfying  
$c_0\leq \rho(t,x)\le C_0$, $M+\sqrt M f(t,x,\xi)\ge0$ and
\begin{align}\label{G1.7}
B_0(t)\leq&\, C\big(\|\sqrt{\rho_0}u_0\|_{L^2}^2+\|f_0\|_{L_{\xi}^2(L^2)}^2\big),\\ \label{G1.8}
B_1(t)+B_2(t)\leq&\, C\big(   \|u_0\|_{H^1}^2+\|f_0\|_{L_{\xi}^2(H^2)}^2   \big),
\end{align}
for any $t\in [0,+\infty)$.
Moreover, 
\begin{gather*}
u\in C([0,+\infty);H^1),\quad f\in C([0,\infty);L_{\xi}^2(H^2)),\\
\rho \in L^\infty(\mathbb R^+\times\mathbb R^3)\cap C([0,\infty);L^p_{\rm loc}(\mathbb R^3)),\quad \text{for}\quad 1\leq p<\infty.
\end{gather*}
Here $C$ is a constant depending on $c_0$ and $C_0$, and $B_0(t)$, $B_1(t)$ and $B_2(t)$ are defined by
\begin{align*}
 B_0(T):=&\,\sup_{t\in[0,T]}\big(\|\sqrt \rho u\|_{L^2}^2+\|f\|_{L_{\xi}^2(L^2)}^2\big)
  +2\int_0^T\big(\|\nabla u\|_{L^2}^2+\|b-u\|_{L^2}^2+\|\{{\mathbf{I}-\mathbf{P}}\}f\|_\nu^2\big)\,{\rm d}t,\\
  B_1(T):=&\,\sup_{t\in[0,T]}
 \Big(\|\nabla u\|_{L^2}^2+\sum_{1\le|\alpha|\le2}\|\partial^\alpha f\|_{L_{\xi}^2(L^2)}^2\Big)+2\int_0^T\Big(\|\sqrt \rho u_t\|_{L^2}^2+\|\nabla^2u\|_{L^2}^2+\|\nabla P\|_{L^2}^2
    +\|\nabla a\|_{H^1}^2\nonumber\\ &\quad \qquad\quad\qquad\qquad\qquad\qquad\qquad\qquad\qquad+\sum_{1\le|\alpha|\le2}
       \big(\|\partial^\alpha(b-u)\|_{L^2}^2+\|\partial^\alpha \{{\mathbf{I}-\mathbf{P}}\}f\|_\nu^2\big)
     \Big)\,{\rm d}t,\nonumber\\
    B_2(T):=&\, \sup_{t\in[0,T]}\sigma(t)
       \big(\|\sqrt \rho u_t\|_{L^2}^2+\|\nabla^2u\|_{L^2}^2+\|\nabla P\|_{L^2}^2\big)
   +\int_0^T \sigma(t)\| u_t\|_{H^1}^2\,{\rm d}t,
\end{align*}
with $\sigma(t)=\min\{{1,t}\}$.
\end{thm}

 \begin{rem}
As in \cite{PZZ-CPDE-2013}, the initial density $\rho_0$ is only required to be bounded above and bounded away from zero.
Compared with the result established in \cite{JLN-2025-JMP},  we remove the requirement that $\rho_0 - 1 \in H^3 \cap L^1$, and the initial regularity assumption for  $(u_0, f_0)$ is reduced to $H^1 \times L_\xi^2(H^2)$.
\end{rem}

\subsection{Strategies and framework of this paper}
Since $\rho_0$ may be discontinuous, we derive estimates for $u$ and $f$ using only the positive upper and lower bounds of $\rho$ (see \eqref{G3.2}). Testing the  \eqref{I4}$_2$ with $u_t$ and applying the Stokes estimate \eqref{G2.3}, along with the estimates for the kinetic and moment equations \eqref{I4} and \eqref{G3.17}, yields uniform bounds for $B_0(T)$ and $B_1(T)$. 
Following the framework established in \cite{PZZ-CPDE-2013}, we adopt the weight function $\sigma(t)=\min\{1,t\}$ to derive the bound for $B_2(T)$ and the regularity property $\nabla u\in L^1(0,T;L^\infty)$ for any finite $T>0$. 
These estimates establish global existence through a standard continuity argument and compactness.

For the sake of uniqueness, we adopt the Lagrangian approach developed in\cite{DM-CPAM-2012,DM-ARMA-2013}. For any two solutions, we denote their respective velocities and pressures as $(v_i,\Pi_i)$, defined in the coordinate systems associated with the corresponding flow maps $X_i$. Setting $\delta v=v_2-v_1$ and $\delta\Pi=\Pi_2-\Pi_1$, we define the energy difference $\delta E(t)$ by (cf. \eqref{Defn-E})
\begin{align*}
  \delta E(t):= \|\nabla_y\delta v\|_{L^\infty_tL^2} +\|(\partial_t\delta v,\nabla_y^2\delta v,       \nabla_y\delta\Pi)\|_{L^2_tL^2}.
\end{align*}
The a priori estimate derived for the difference system \eqref{G4.18} reduces the proof of uniqueness to verifying the inequality \eqref{G4.19}. The time-weighted a priori bounds allow us to control the terms $\delta F_1$, $\delta F_2$, $\nabla_y {\rm div}_yR$, and $\partial_tR$ in the space $L^2_tL^2$ by the quantity $CE_0^{\frac{1}{2}}t^{\frac{1}{4}}\delta E(t)$. The additional coupling term $\delta G$ is explicitly defined as
\begin{align*}
  \delta G(t,y):= (b_2-u_2-a_2u_2)(t,X_2(t,y)) -(b_1-u_1-a_1u_1)(t,X_1(t,y)).
\end{align*}
By estimating $f_2 - f_1$ in Eulerian coordinates and comparing the particle moments along $X_1$ and $X_2$, we consequently obtain (see \eqref{G4.26} and \eqref{G4.28}):  
\begin{align*}  
\|f_2 - f_1\|_{L^\infty_t L^2_\xi(L^2)} + \|\delta G\|_{L^2_t L^2} \lesssim \big(1 + E_0^{\frac{1}{2}}\big) t\, \delta E(t).  
\end{align*}  
Combining these estimates yields, for $0 < t \leq T \leq 1$,  
\begin{align*}  
\delta E(t) \lesssim \varepsilon(t)\, \delta E(t),  
\end{align*}  
where $\varepsilon(t) := E_0^{\frac{1}{2}} t^{\frac{1}{4}} + \big(1 + E_0^{\frac{1}{2}}\big) t$.  
Choosing $T > 0$ such that $C \varepsilon(T) < 1$ implies $\delta E(t) = 0$ on $[0, T]$, and hence the two solutions coincide.  
Thus, the global existence and uniqueness  in Theorem \ref{T1.1} are established.

The rest of this paper is organized as follows. In Section 2, we introduce the preliminary notations, the macro-micro decomposition, several properties of the Fokker-Planck operator, and a set of useful lemmas that will be leveraged throughout the paper. In Section 3, we derive the a priori estimates for the Cauchy problem \eqref{I4}--\eqref{I5}, and further prove the global existence part of Theorem \ref{T1.1}. In Section 4, we focus on the Lagrangian formulation and present the proof for the uniqueness part of Theorem \ref{T1.1}.

\section{Preliminaries}

\subsection{Notations}

We use $C$ to denote a generic positive constant that may vary from line to line and is independent of the time variable $t$.
The notation $A \sim B$ means $\frac{A}{C} \leq B \leq CA$ for some constant $C>0$. The notation $A \lesssim B$ indicates that $A \leq CB$. For any Banach space $X$, we define the norm $\|(g,h)\|_X:=\|g\|_X+\|h\|_X$ for  $g,h\in X$.
For brevity, we use $\langle\cdot,\cdot\rangle$ to denote the inner product on the Hilbert space $L_{\xi}^2(\mathbb{R}^3_\xi)$, that is, 
\begin{align*}  
\langle g,h \rangle = \int_{\mathbb{R}^3} g(\xi) h(\xi)  {\rm d}\xi,  
\end{align*}
for the functions $g,h\in  L_{\xi}^2(\mathbb{R}^3_\xi)$.
We define the weight function $\nu(\xi)=1+|\xi|^2$ and denote the corresponding norm    by
\begin{align*}
|g|_\nu^2:=\int_{\mathbb{R}_\xi^3}
\big(|\nabla_\xi g|^2+\nu(\xi)|g|^2\big)\mathrm{d}v,
\qquad g=g(\xi),
\end{align*}
and
\begin{align*}
\|g\|_\nu^2
:=\int_{\mathbb R^3_{x}}\!\!\int_{ \mathbb{R}_\xi^3}
\big(|\nabla_\xi g|^2+\nu(\xi)|g|^2\big)\,
\mathrm{d}\xi\,\mathrm{d}x,
\qquad g=g(x,\xi).
\end{align*}

For any multi-index $\alpha=(\alpha_{1},\alpha_{2},\alpha_{3})$, we denote $\partial^\alpha = \partial_x^\alpha := \partial_{x_1}^{\alpha_1} \partial_{x_2}^{\alpha_2} \partial_{x_3}^{\alpha_3}$. The length of $\alpha$ is $|\alpha| = \alpha_1 + \alpha_2 + \alpha_3$.
For the sake of brevity, we further denote $\partial_i = \partial_{x_i}$ for $i=1,2,3$, and use $\nabla$ and $\Delta$ in place of $\nabla_x$ and $\Delta_x$, respectively.
For each integer $m\geq0$, we equip
$H^m=H^m(\mathbb{R}_x^3)$ and
$L_{\xi}^2(H^m)=L^2(\mathbb{R}_\xi^3;H^m(\mathbb{R}_x^3))$
with the respective norms
\begin{align*}
\|g\|_{H^m}
&:=\sum_{|\alpha|\leq m}\|\partial^\alpha g\|_{L^2},
\qquad g=g(x),
\end{align*}
and 
\begin{align*}
\|g\|_{L_{\xi}^2(H^m)}
:=\sum_{|\alpha|\leq m}\|\partial^\alpha g\|_{L_{x,\xi}^2},
\qquad g=g(x,\xi),
\end{align*}
where $\|\cdot\|_{L_{x,\xi}^2}$ denotes the usual norm on
$L_{x,\xi}^2:=L^2(\mathbb{R}_x^3\times\mathbb{R}_\xi^3)$.
We also write $L_{\xi}^2(L^p)=L^2(\mathbb{R}_\xi^3;L^p(\mathbb{R}_x^3))$
and denote its norm by $\|\cdot\|_{L_{\xi}^2(L^p)}$.

For a Banach space $X$ and an interval $I \subset \mathbb{R}$,  $C(I;X)$ denotes the set of all continuous $X$-valued functions defined on $I$, and $L^q(I;X)$ denotes the set of all measurable $X$-valued functions on $I$ that are $q$-integrable. When $I=(0,T)$, the norm on $L^q(I;X)$ is denoted by $\|\cdot\|_{L^q_T(X)}$. Furthermore, for a given Banach space $X$, we define the norm of a pair $(g,h)$ as $\|(g,h)\|_{X}:=\|g\|_{X}+\|h\|_{X}$, where both $g=g(x)$ and $h=h(x)$ are elements of $X$.

\subsection{Macro-micro decomposition and properties of $\mathcal{L}$}
Motivated by \cite{Gy-IUMJ-2004,DFT-2010-CMP}, we introduce a macro--micro
decomposition based on the orthogonal projection
\begin{align*}
\mathbf{P}:L_{\xi}^2(\mathbb{R}^3)
\longrightarrow
\mathrm{Span}\{\sqrt{M},\xi_1\sqrt{M},\xi_2\sqrt{M},\xi_3\sqrt{M}\}.    
\end{align*}
The operator $\mathbf{P}$ can be decomposed as
\begin{align*}
 \mathbf{P}=\mathbf{P}_0\oplus\mathbf{P}_1,   
\end{align*}
where $\mathbf{P}_0f=a\sqrt{M}$, and $\mathbf{P}_1f=b\cdot \xi\sqrt{M}$  for any $f=f(t,x,\xi)$.
Accordingly, $f$ admits the decomposition
\begin{align}\label{G2.1}
f=\mathbf{P}f+\{\mathbf{I}-\mathbf{P}\}f,
\end{align}
where $\mathbf{P}f$ and $\{\mathbf{I}-\mathbf{P}\}f$ are the
macroscopic and microscopic components, respectively.

Since $\mathcal{L}\mathbf{P}_0 f = 0$ and $\mathcal{L}\mathbf{P}_1 f = -\mathbf{P}_1 f$,  applying $\mathcal{L}$ to \eqref{G2.1} yields  
\begin{align*}
\mathcal{L}f
=\mathcal{L}\{\mathbf{I}-\mathbf{P}\}f
 +\mathcal{L}\mathbf{P}f
=\mathcal{L}\{\mathbf{I}-\mathbf{P}\}f-\mathbf{P}_1f.    
\end{align*}
By leveraging the self-adjointness property of $\mathcal{L}$ and orthogonality of the decomposition \eqref{G2.1}, we have
\begin{align*}
\langle-\mathcal{L}f,f\rangle
=
\big\langle
-\mathcal{L}\{\mathbf{I}-\mathbf{P}\}f,
\{\mathbf{I}-\mathbf{P}\}f
\big\rangle
+|b|^2.    
\end{align*}
Then,  by applying the coercivity estimate for the Fokker--Planck operator
to the microscopic component, as in \cite{AMTU-CPDE-2001},
we therefore arrive at
\begin{align}\label{G2.2}
\langle-\mathcal{L}f,f\rangle
\geq
\lambda_0\left|\{\mathbf{I}-\mathbf{P}\}f\right|_\nu^2
+|b|^2,
\end{align}
for some constant $\lambda_0>0$.

\subsection{Analytic tools}
We first introduce some Gagliardo–Nirenberg and Sobolev interpolation inequalities.
\begin{lem} [{\!\!\cite[Lemma 2.1]{CDM-krm-2011}} and {\cite[Lemmas 2.1--2.2]{Dk-MZ-1992}}]\label{L2.1}   
For any $g,h\in H^2(\mathbb{R}^3)$ and any multi-index $\alpha$  with $1\leq|\alpha|\leq2$, it holds that
\begin{align*}
\|g\|_{L^{\infty(\mathbb{R}^3)} } \lesssim&\, \|\nabla  g\|_{L^{2}(\mathbb{R}^3)}^{\frac{1}{2}}
\|\nabla^{2}g\|_{L^{2} (\mathbb{R}^3)}^{\frac{1}{2}}, \\
\|gh\|_{H^{1}(\mathbb{R}^3) }  \lesssim&\, \|g\|_{H^{1}(\mathbb{R}^3) }\|\nabla  h\|_{H^{1}(\mathbb{R}^3) }, \\
\|\partial^{\alpha}(gh)\|_{L^{2}(\mathbb{R}^3) }
\lesssim&\,\|\nabla  g\|_{H^{1}(\mathbb{R}^3) }\|\nabla  h\|_{H^{1}(\mathbb{R}^3) },\\
\|g\|_{L^6(\mathbb{R}^3)} \lesssim&\,  \|\nabla  g\|_{L^2(\mathbb{R}^3)} ,\\
  \|g\|_{L^q (\mathbb{R}^3)} \lesssim&\, \|g\|_{H^1(\mathbb{R}^3) }, \quad 2\leq q\leq 6.
\end{align*}
\end{lem} 

Then, we present the following commutator estimates.

\begin{lem}[{{\!\!\cite{commutator1}} and \cite[Appendix]{commutator2}}]\label{LL2.2}
Let $g_1$ and $g_2$ be Schwartz functions. For $k\geq 1$, one has
\begin{align*}
\|\nabla^{k}(g_1g_2) \|_{L^r(\mathbb{R}^3)} \lesssim&\, \|g_1\|_{L^{r_1}(\mathbb{R}^3) }\|\nabla^{k}g_2\|_{L^{r_2} }+ \|g_2\|_{L^{r_3}(\mathbb{R}^3) }\|\nabla^{k}g_1\|_{L^{r_4} (\mathbb{R}^3)},\\
\|\nabla^{k}(g_1g_2)-g_1\nabla^k g_2 \|_{L^r(\mathbb{R}^3)} \lesssim&\, \|\nabla g_1\|_{L^{r_1}(\mathbb{R}^3)}\|\nabla^{k-1}g_2\|_{L^{r_2}(\mathbb{R}^3)}+ \|g_2\|_{L^{r_3}(\mathbb{R}^3)}\|\nabla^{k}g_1\|_{L^{r_4}(\mathbb{R}^3)},    
\end{align*}
where $1<r,r_2,r_4<\infty$ and $r_i(1\leq i\leq 4)$ satisfy 
\begin{align*}
\frac{1}{r_1}+\frac{1}{r_2}=\frac{1}{r_3}+\frac{1}{r_4}=\frac{1}{r}.   
\end{align*}
\end{lem}

Finally, we recall the classical Stokes estimate.
\begin{lem}[{\!\!\cite {Galdi-Book-2011}}]\label{L2.2}
Let $(u,g)$ solve  
\begin{equation*} 
\left\{\begin{aligned}
& -\Delta u+\nabla g=h,  \\
& {\rm div}\,u=0.
 \end{aligned}
 \right.
\end{equation*}
We have the following regularity estimate:
\begin{align}\label{G2.3}
\|\nabla^2 u\|_{L^p}+ \|\nabla g\|_{L^p}\lesssim \|h\|_{L^p},    
\end{align}
for any $1<p<\infty$.
\end{lem}

\section{Global existence of  the solution}

In this section, we assume that the system \eqref{I4}--\eqref{I5} admits a solution $(\rho,u,f)$, where   $(u,f)$ possesses sufficient regularity and fast decay at infinity, and the solution is defined over the time interval $[0, T)$ with $T > 0$.

\subsection{A priori estimates}

\begin{lem}\label{L3.1}
For strong solutions of the system \eqref{I4}--\eqref{I5}, we have
\begin{align}\label{G3.1}
  &\frac12\frac{\rm d}{{\rm d}t}
       \big(\|\sqrt \rho u\|_{L^2}^2+\|f\|_{L_{\xi}^2(L^2)}^2\big)
       +\lambda_1\big(\|\nabla u\|_{L^2}^2+\|b-u\|_{L^2}^2+\|\{\mathbf{I}-\mathbf{P}\}f\|_{\nu}^2\big)\nonumber\\
 &\quad\lesssim
  \|f\|_{L_{\xi}^2(H^2)}
       \big(\|\nabla u\|_{L^2}^2+\|b-u\|_{L^2}^2+ \|\{\mathbf{I}-\mathbf{P}\}f\|_{\nu}^2 \big),  
\end{align}
for some constant $\lambda_1>0$.
\end{lem}

\begin{proof}
First of all, it follows from the transport equation of \eqref{I1}$_1$ and \eqref{G1.5} that
\begin{align}\label{G3.2}
c_0\leq \rho(t,x)\leq C_0,   \quad \text{for}\quad \mathbb R^+\times\mathbb R^3. 
\end{align}
Multiplying  \eqref{I4}$_2$ by $u$, integrating over $\mathbb R^3$, and utilizing   \eqref{I4}$_3$, we have
\begin{align}\label{G3.3}
\frac{1}{2}\frac{{\rm d}}{{\rm d}t} \|\sqrt{\rho} u\|_{L^2}^2+\|\nabla u\|_{L^2}^2+\|u\|_{L^2}^2=\int_{\mathbb{R}^3} u\cdot b\,{\rm d}x-\int_{\mathbb R^3} a|u|^2\,{\rm d}x    
\end{align}
Multiplying \eqref{I4}$_3$ by $f$ and integrating over $\mathbb R^3_{x}\times\mathbb R^3_{\xi}$,  we obtain
\begin{align}\label{G3.4}
\frac{1}{2}\frac{{\rm d}}{{\rm d}t} \|f\|_{L_{\xi}^2(L^2)}^2+\|b\|_{L^2}^2-\int_{\mathbb R^3}\langle\mathcal{L} \{\mathbf{I}-\mathbf{P}\}f,  \{\mathbf{I}-\mathbf{P}\}f\rangle\,{\rm d}x=  \int_{\mathbb R^3}u\cdot b\,{\rm d}x
+\frac{1}{2}\int_{\mathbb{R}^3} u\cdot\langle \xi f,f\rangle \,{\rm d}x
\end{align}
The macro-micro decomposition \eqref{G2.1} gives
\begin{align}\label{G3.5}
\frac{1}{2}\int_{\mathbb{R}^3} u\cdot\langle \xi f,f\rangle \,{\rm d}x=&\,\int_{\mathbb R^3} a|u|^2\,{\rm d}x+ \int_{\mathbb R^3} au\cdot(b-u) \,{\rm d}x+\int_{\mathbb R^3} u\cdot\langle \xi\mathbf{P}f, \{\mathbf{I}-\mathbf P\}f\rangle\, {\rm d}x\nonumber\\
&+\frac{1}{2}\int_{\mathbb{R}^3} u\cdot\langle \xi, |\{\mathbf{I}-\mathbf{P}\}f|^2  \rangle \,{\rm d}x.
\end{align}
Combining \eqref{G3.3}, \eqref{G3.4} and \eqref{G3.5}, and \eqref{G2.2}, we arrive at
\begin{align}\label{G3.6}
&\frac12\frac{\rm d}{{\rm d}t}
       \big(\|\sqrt \rho u\|_{L^2}^2+\|f\|_{L_{\xi}^2(L^2)}^2\big)+ \|b-u\|_{L^2}^2+\|\nabla u\|_{L^2}^2+ \lambda_0 \|\{\mathbf I-\mathbf{P}\}f\|_{\nu}^2 \nonumber\\
      &\quad \leq  \int_{\mathbb R^3} au\cdot(b-u) \,{\rm d}x+ \int_{\mathbb R^3} u\cdot\langle \xi\mathbf{P}f, \{\mathbf{I}-\mathbf P\}f\rangle\, {\rm d}x+\frac{1}{2}\int_{\mathbb{R}^3} u\cdot\langle \xi, |\{\mathbf{I}-\mathbf{P}\}f|^2  \rangle \,{\rm d}x\nonumber\\
       &\quad\quad\equiv: \sum_{j=1}^3I_{j}.
\end{align}
By applying Lemma \ref{L2.1} and using Hölder’s and Young’s inequalities, we derive  
\begin{align}\label{G3.7}
I_1\lesssim&\, \|a\|_{L^3}\|u\|_{L^6} \|b-u\|_{L^2}\lesssim    \|f\|_{L_{\xi}^2(H^2)}
       \big(\|\nabla u\|_{L^2}^2+\|b-u\|_{L^2}^2 \big) , \\ \label{G3.8}
       I_2\lesssim&\, \|u\|_{L^6}\|(a,b)\|_{L^3} \|\{\mathbf{I}-\mathbf{P}\}f\|_{\nu}\lesssim  \|f\|_{L_{\xi}^2(H^2)}
       \big(\|\nabla u\|_{L^2}^2 + \|\{\mathbf{I}-\mathbf{P}\}f\|_{\nu}^2 \big), \\ \label{G3.9}
       I_3\lesssim&\, \|u\|_{L^6}\|\{\mathbf{I}-\mathbf{P}\}f\|_{L_{\xi}^2(L^3)} \|\nu^\frac{1}{2}\{\mathbf{I}-\mathbf{P}\}f\|_{L_{\xi}^2(L^2)}\lesssim  \|f\|_{L_{\xi}^2(H^2)}
       \big(\|\nabla u\|_{L^2}^2 + \|\{\mathbf{I}-\mathbf{P}\}f\|_{\nu}^2 \big).
\end{align}
Putting the estimates \eqref{G3.7}--\eqref{G3.9} into \eqref{G3.6}, we obtain \eqref{G3.1}.
\end{proof}

\begin{lem}\label{L3.2}
For strong solutions of the system \eqref{I4}--\eqref{I5}, we have
\begin{align}\label{G3.10}
&\frac12\frac{\rm d}{{\rm d}t}\|\nabla u\|_{L^2}^2
 +\lambda_2\big(\|\sqrt \rho u_t\|_{L^2}^2+\|\nabla^2u\|_{L^2}^2+\|\nabla P\|_{L^2}^2\big)  \nonumber\\
 &\quad\lesssim \|b-u\|_{L^2}^2
       +\|f\|_{L_{\xi}^2(H^2)}^2\|\nabla u\|_{L^2}^2
       +\|u\|_{H^1}^2\|\nabla^2u\|_{L^2}^2.    
\end{align}
for some constant $\lambda_2>0$.
\end{lem}

\begin{proof}
Taking the $L^2$ inner product of   \eqref{I4}$_2$ with $u_t$ yields 
\begin{align}\label{G3.11}
 \frac12\frac{\rm d}{{\rm d}t}\|\nabla u\|_2^2+\|\sqrt \rho u_t\|_2^2
 =&\,\int_{\mathbb R^3}(b-u-au) \cdot u_t\,{\rm d}x-\int_{\mathbb R^3} \rho(u\cdot\nabla u)\cdot u_t\,{\rm d}x\nonumber\\
 \leq&\,\frac12\|\sqrt \rho u_t\|_{L^2}^2
 +C\big(\|b-u-au\|_2^2+\|u\cdot\nabla u\|_{L^2}^2\big).
\end{align}
We rewrite \eqref{I4}$_2$ as
\begin{align}\label{NJKG3.12}
-\Delta u+\nabla P=-\rho(  u_{t}+u\cdot\nabla u)+b-u-au.    
\end{align}
By using the Stokes estimate \eqref{G2.3}, one has
\begin{align}\label{G3.12}
    \|\nabla^2u\|_{L^2}^2+\|\nabla P\|_{L^2}^2
 \lesssim \|\sqrt \rho u_t\|_{L^2}^2+\|b-u-au\|_{L^2}^2+\|u\cdot\nabla u\|_{L^2}^2 
\end{align}

Adding \eqref{G3.11} and $\kappa_1\times$  \eqref{G3.12}, and using Lemma \ref{L2.1}, we deduce that
\begin{align*}
&\frac12\frac{\rm d}{{\rm d}t}\|\nabla u\|_{L^2}^2
 + \Big(\frac{1}{2}-C\kappa_1\Big)\|\sqrt \rho u_t\|_{L^2}^2+C\kappa_1\big(\|\nabla^2u\|_{L^2}^2+\|\nabla P\|_{L^2}^2 \big)  \nonumber\\
 &\quad\lesssim \|b-u-au\|_{L^2}^2+\|u\cdot\nabla u\|_{L^2}^2 \nonumber\\
&\quad\quad  \lesssim\|b-u\|_{L^2}^2
       +\|f\|_{L_{\xi}^2(H^2)}^2\|\nabla u\|_{L^2}^2
       +\|u\|_{H^1}^2\|\nabla^2u\|_{L^2}^2,
\end{align*}
for some constant $\kappa_1>0$.
By choosing  $C\kappa_1<\frac{1}{4}$, we end up with \eqref{G3.10}.
\end{proof}

\begin{lem}\label{L3.3}
For strong solutions of the system \eqref{I4}--\eqref{I5}, we have
\begin{align}\label{G3.13}
&\frac12\frac{\rm d}{{\rm d}t}
 \sum_{1\le|\alpha|\le2}\|\partial^\alpha f\|_{L_{\xi}^2(L^2)}^2
+\lambda_3\sum_{1\le|\alpha|\le2}
 \big(\|\partial^\alpha b\|_2^2 +\|\partial^\alpha \{\mathbf{I}-\mathbf{P}\}f\|_\nu^2\big)\nonumber\\
 &\quad\lesssim \big(1+\|f\|_{L_{\xi}^2(H^2)}^2\big)\|\nabla u\|_{H^1}^2,   
\end{align}
for some constant $\lambda_3>0$.
\end{lem}

\begin{proof}
Applying the   operator $\partial^\alpha$ with $1\leq |\alpha|\leq 2$ to  \eqref{I4}$_4$, multiplying the resulting equation by $\partial^\alpha f$, then integrating over $\mathbb R^3_{x}\times\mathbb R^3_{\xi}$ and utilizing   \eqref{G2.2}, we arrive at
\begin{align}\label{G3.14}
 &\frac12\frac{\rm d}{{\rm d}t}
\|\partial^\alpha f\|_{L_{\xi}^2(L^2)}^2+\lambda_0\|\partial^\alpha\{\mathbf{I}-\mathbf{P}\}f\|_{\nu}^2 +\|\partial^\alpha b\|_{L^2}^2 \nonumber\\
&\quad\leq \int_{\mathbb R^3}\partial^\alpha u\cdot\partial^\alpha b\,{\rm d}x+\int_{\mathbb R^3}\big\langle \partial^\alpha(uf),\nabla_{\xi}\partial^\alpha f+\frac{\xi}{2}\partial^\alpha f
\big\rangle\,{\rm d}x\nonumber\\
&\quad\quad\equiv:J_1+J_2.
\end{align}
It follows from Lemma \ref{L2.1} and Young's inequality that
\begin{align}\label{G3.15}
 J_1\lesssim  \|\partial^\alpha u\|_{L^2}\|\partial^\alpha b\|_{L^2}\leq \frac{1}{4} \|\partial^\alpha b\|_{L^2}^2+C  \|\partial^\alpha u\|_{L^2}^2.  
\end{align}

Using macro-micro decomposition \eqref{G2.1}, we have
\begin{align*}
 \nabla_{\xi}\partial^\alpha f+\frac{\xi}{2}\partial^\alpha f=\partial^\alpha b\sqrt{M}+\nabla_{\xi}\{\mathbf I-\mathbf{P}\}\partial^\alpha f+\frac{\xi}{2}\{\mathbf{I}-\mathbf{P}\}\partial^\alpha f,
\end{align*}
which together with Lemma \ref{L2.1} implies that
\begin{align}\label{G3.16}
 J_2\lesssim &\, \|\partial^\alpha (uf)\|_{L_{\xi}^2(L^2)}\big(  \|\partial^\alpha b\|_{L^2}+  \|\partial^\alpha \{\mathbf I-\mathbf{P}\}f\|_{\nu}   \big)  \nonumber\\
 \leq&\, \frac{1}{4}\|\partial^\alpha b\|_{L^2}^2+\frac{\lambda_0}{2}\|\partial^\alpha \{\mathbf I-\mathbf{P}\}f\|_{\nu}^2+C\|f\|_{L_{\xi}^2(H^2)}^2 \|\nabla u\|_{H^1}^2.
\end{align}
Substituting the estimates \eqref{G3.15}–\eqref{G3.16} into \eqref{G3.14} and summing over $1 \leq |\alpha| \leq 2$ yields \eqref{G3.13}.
\end{proof}

Next, we proceed to derive the estimate for the dissipation rate $\|\nabla a\|_{H^1}$. Motivated by \cite{SK-HMJ-1985}, we first establish the following coupled hyperbolic-parabolic system for the variables $a$ and $b$
(cf. \cite[Equations (23)--(24)]{CDM-krm-2011}):

\begin{equation} \label{G3.17}
\left\{\begin{aligned}
& a_{t}+{\rm div}\,b=0,  \\
& b_{t}+\nabla a+ {\rm div}\, \Gamma(\{\mathbf{I}-\mathbf{P}\}f)=-b+u(1+a),
 \end{aligned}
 \right.
\end{equation}
where $\Gamma$ is the moment functional defined by 
\begin{align*}
 \Gamma_{ij}(g)=\langle (\xi_i\xi_{j}-1) \sqrt{M}, g\rangle,\quad \text{for any}\quad g=g(\xi).    
\end{align*}

\begin{lem}\label{L3.4}
For strong solutions of the system \eqref{I4}--\eqref{I5}, we have
\begin{align}\label{G3.18}
 &\frac{{\rm d}}{{\rm d}t}\sum_{|\alpha|\le1}
        \int_{\mathbb R^3}\partial^\alpha b\cdot\nabla\partial^\alpha a\,{\rm d}x
        +\frac12\|\nabla a\|_{H^1}^2  \nonumber\\
 &\quad\lesssim  \|b-u\|_{L^2}^2+\|\nabla u\|_{L^2}^2 +\|f\|_{L_{\xi}^2(H^2)}^2\|\nabla u\|_{L^2}^2
       +\sum_{1\le|\alpha|\le2}
          \big (\|\partial^\alpha b\|_{L^2}^2 +\|\partial^\alpha \{\mathbf{I}-\mathbf{P}\}f\|_{\nu}^2\big). 
\end{align}
\end{lem}

\begin{proof}
Take $\alpha$ with $|\alpha| \leq 1$. It follows from \eqref{G3.17}$_1$ and \eqref{G3.17}$_2$ that  
\begin{align}\label{G3.19}
 &\frac{{\rm d}}{{\rm d}t}\int\partial^\alpha b\cdot\nabla\partial^\alpha a\,{\rm d}x+\|\nabla\partial^\alpha a\|_{L^2}^2 \nonumber\\
 =&\, -\int_{\mathbb R^3} {\rm div}\,\partial^\alpha\Gamma(\{\mathbf{I}-\mathbf{P}\}f) \cdot\nabla\partial^\alpha a\,{\rm d}x -\int_{\mathbb R^3}\partial^\alpha(b-u)\cdot\nabla\partial^\alpha a\,{\rm d}x \nonumber\\
 &+\int_{\mathbb R^3}\partial^\alpha(au)\cdot\nabla\partial^\alpha a\,{\rm  d}x-\int_{\mathbb R^3}\partial^\alpha b\cdot
\nabla{\rm div}\,\partial^\alpha b\,{\rm d}x\nonumber\\
\equiv:&\, \sum_{j=1}^4K_{j}.
\end{align}
Since $\Gamma$ can absorb any velocity derivative and any velocity weight, by virtue of Young's inequality, we obtain
\begin{align}\label{G3.20}
 K_1\leq \frac18\|\nabla a\|_{H^1}^2
       +\|\partial^\alpha \{\mathbf{I}-\mathbf{P}\}f\|_{L_{\xi}^2(L^2)}^2   
\end{align}
By leveraging Lemma \ref{L2.1} and Young's inequality, we have
\begin{align}\label{G3.21}
K_2\leq &\,  \frac18\|\nabla a\|_{H^1}^2+C\|b-u\|_{H^1}^2\nonumber\\
 \leq&\frac18\|\nabla a\|_{H^1}^2
       +C\big(\|b-u\|_{L^2}^2+\|\nabla b\|_{L^2}^2+\|\nabla u\|_{L^2}^2\big).
\end{align}
Thanks to the divergence-free condition \eqref{I4}, by using integration by parts and Lemma \ref{L2.2}, one obtains
\begin{align}\label{G3.22}
K_3\lesssim&\, \|\partial^\alpha (au)-u\cdot\partial^\al a\|_{L^2} \|\nabla \partial^\alpha a\|_{L^2}-\frac{1}{2}\int_{\mathbb R^3} |\partial^\alpha a|^2 {\rm div}\,u\,{\rm d}x \nonumber\\
\lesssim&\,\|a\|_{L^\infty}\|\nabla u\|_{L^2}\|\nabla^2 a\|_{L^2}\nonumber\\
\leq&\, \frac18\|\nabla a\|_{H^1}^2
       +C\|f\|_{L_{\xi}^2(H^2)}^2\|\nabla u\|_{L^2}^2.
\end{align}

Finally, for the remaining term $K_4$,  by integration by parts yields
\begin{align}\label{G3.23}
K_4=    \|\partial^\alpha{\rm div}\,b\|_{L^2}^2.
\end{align}
Plugging   the estimates \eqref{G3.20}–\eqref{G3.23} into \eqref{G3.19} and summing over   $\alpha$ with $|\alpha|\leq 1$, We directly obtain \eqref{G3.18}.
\end{proof}

Combining Lemmas \ref{L3.1} to \ref{L3.4}, one can complete the proof of the {\it uniform-in-time} a priori estimates as follows. We define a total temporal energy functional $\mathcal E(t)$ and the corresponding dissipation rate $\mathcal D(t)$ by 
\begin{align}\label{G3.24}
 \mathcal E(t):=&\,
 \frac12\big (\|\sqrt{\rho}\,u\|_{L^2}^2+\|f\|_{L_{\xi}^2(L^2)}^2\big )
 +\frac{\eta_1}{2}\|\nabla u\|_2^2
 +\frac{\eta_2}{2}
       \sum_{1\le|\alpha|\le2}\|\partial^\alpha f\|_{L_{\xi}^2(L^2)}^2 \nonumber\\
 &+\eta_3\sum_{|\alpha|\le1}
       \int_{\mathbb R^3}
       \partial^\alpha b\cdot\nabla\partial^\alpha a\,{\rm d}x,    
\end{align}
and 
\begin{align}\label{G3.25}
 \mathcal D(t):=&\,
 \|\nabla u\|_{H^1}^2+\|b-u\|_{L^2}^2+\|\{\mathbf{I}-\mathbf{P}\}f\|_{\nu}^2
 +\|\sqrt{\rho}\,u_t\|_{L^2}^2
 + \|\nabla P\|_{L^2}^2 \nonumber\\
 &+\sum_{1\le|\alpha|\le2}
       \big(\|\partial^\alpha b\|_{L^2}^2
                  +\|\partial^\alpha \{\mathbf{I}-\mathbf{P}\}f\|_{\nu}^2\big)
 +\|\nabla a\|_{H^1}^2.  
\end{align}
where $0 < \eta_3 \ll \eta_2 \ll \eta_1 \ll 1$ are sufficiently small positive constants.

\begin{prop}\label{Prop3.1}
Assume that  $(\rho,u,f)$ is a strong solution to the Cauchy problem
\eqref{I4}--\eqref{I5}. Under the assumption of \eqref{G1.6},  
we have  the following estimates:
\begin{align}\label{G3.26}
    B_0(T)\leq&\, C_1\big(\|\sqrt{\rho_0}u_0\|_{L^2}^2+\|f_0\|_{L_{\xi}^2(L^2)}^2\big),\\ \label{G3.27}
   B_1(T)\leq&\, C_1\big(   \|u_0\|_{H^1}^2+\|f_0\|_{L_{\xi}^2(H^2)}^2   \big),
\end{align}
where $C_1 > 0$ is a constant independent of the time $T$.
\end{prop}

\begin{proof}
By adding \eqref{G3.1}, $\eta_1\times$ \eqref{G3.10}, $\eta_2\times$ \eqref{G3.13} and $\eta_3\times$ \eqref{G3.18}, we obtain that 
\begin{align*} 
\frac{{\rm d}}{{\rm d}t}\mathcal{E}(t)+  \lambda_4 \mathcal{D}(t)\leq C(\eta_1+\eta_2+\eta_3) \mathcal{D}(t)+C\big( \sqrt{{\mathcal{E} (t)}}+\mathcal{E}(t)\big) \mathcal{D}(t), 
\end{align*}
for some constant $\lambda_4>0$  satisfying $0<\lambda_{4}<\min\big\{\lambda_1,\eta_1\lambda_2,\eta_2\lambda_3,\frac{1}{2}\eta_3\big\}$.
By using the smallness of $\eta_1$, $\eta_2$, and $\eta_3$, we further have
\begin{align}\label{G3.28}
 \frac{{\rm d}}{{\rm d}t}\mathcal{E}(t)+  \lambda_5 \mathcal{D}(t)\leq  C\big( \sqrt{{\mathcal{E}(t)}}+\mathcal{E}(t)\big) \mathcal{D}(t),    
\end{align}
for some constant $\lambda_5>0$ and any $0\leq t <T$. 
By using \eqref{G3.2} and Young's inequality, we find that
\begin{align*}
 \mathcal{E}(t)\sim \|u(t)\|_{H^1}^2+\|f(t)\|_{L_{\xi}^2(H^2)}^2.   
\end{align*}

As long as
\begin{align}\label{G3.29}
\sup_{0\leq t<T } \{\|u(t)\|_{H^1} +\|f(t)\|_{L_{\xi}^2(H^2)}\} \leq \delta   
\end{align} 
  is sufficiently small, then integrating \eqref{G3.28} yields  
\begin{align}\label{G3.30}
\mathcal{E}(t)+\lambda_6 \int_0^t \mathcal{D}(s)\,{\rm d}s\leq \mathcal{E}(0),    
\end{align}
for some constant $\lambda_6>0$ and
 any $0\leq t<T$. Moreover, \eqref{G3.29} can be justified by choosing  
\begin{align*}
  \mathcal{E}(0)\sim \|u_0\|_{H^1}^2+\|f_0\|_{L_{\xi}^2(H^2)}^2   
\end{align*}
sufficiently small.  Thus, \eqref{G3.27} follows from \eqref{G3.10}.
Then, integrating \eqref{G3.1} and using \eqref{G3.29}, we obtain \eqref{G3.26}. 
\end{proof}

\subsection{Time-weighted estimates}
\begin{prop}\label{Prop3.2}
Assume that  $(\rho,u,f)$ is a strong solution to the Cauchy problem
\eqref{I4}--\eqref{I5}. Under the assumption of \eqref{G1.6},  
we have  the following estimates:
\begin{align}\label{G3.31}
B_2(T)     \leq  C_2  \big(   \|u_0\|_{H^1}^2+\|f_0\|_{L_{\xi}^2(H^2)}^2   \big),   
\end{align}
where $C_2 > 0$ is a constant independent of the time $T$.
\end{prop}

\begin{proof}
Applying the differential operator  $\partial_{t}$ to \eqref{I4}$_2$, one gets
\begin{align}\label{G3.33}
 \rho u_{tt}+\rho u\cdot\nabla u_t-\Delta u_t+\nabla P_t
   =b_{t}-u_{t}-(au)_{t}-\rho_tu_t-\rho_t(u\cdot\nabla u)-\rho u_t\cdot\nabla u.   
\end{align}
Multiplying equation \eqref{G3.33} by $u_{t}$ and then integrating over $\mathbb R^3$ yields
\begin{align}\label{G3.34}
&\frac12\frac{\rm d}{{\rm d}t}\|\sqrt{\rho} u_t\|_{L^2}^2+\|\nabla u_t\|_{L^2}^2+\int_{\mathbb R^3}(1+a)|u_{t}|^2\,{\rm d}x\nonumber\\
&\quad=-2\int_{\mathbb{R}^3} \rho(u\cdot\nabla u_t)\cdot u_t\,{\rm d}x-\int_{\mathbb{R}^3} \rho(u_t\cdot\nabla u)\cdot u_t\,{\rm d}x-\int_{\mathbb{R}^3} \rho u\cdot\nabla[(u\cdot\nabla u)\cdot u_t]\,{\rm d}x\nonumber\\
 &\quad\quad +\int_{\mathbb{R}^3}\Gamma(\{\mathbf{I}-\mathbf{P}\}f):\nabla u_{t} \,{\rm d}x-\int_{\mathbb{R}^3} (b-u-au)\cdot u_{t}\,{\rm d}x-\int_{\mathbb R^3}a_{t}u\cdot u_{t}\,{\rm d}x \nonumber\\
 &\quad\quad\equiv:\sum_{j=1}^6\mathcal{I}_{j},    
\end{align}
where we used ${\rm div}\,u_{t}=0$.
By leveraging H\"{o}lder's and Young's inequalities,  and Lemma \ref{L2.1}, we derive
\begin{align}\label{G3.35}
 \mathcal{I}_1+\mathcal{I}_2\lesssim&\, (\|u\|_{L^\infty}+\|\nabla u\|_{L^3}) \|u_{t}\|_{L^2}(\|\nabla u_{t}\|_{L^2}+\|u_{t}\|_{L^6})\nonumber\\
 \leq&\, \frac14\|\nabla u_t\|_2^2
       +C\|\nabla u\|_{H^1}^2\|\sqrt\rho\,u_t\|_{L^2}^2, 
\end{align}
and
\begin{align}\label{G3.36}
  \mathcal{I}_3\lesssim&\, \|u\|_{L^6}^2\|\nabla u\|_{L^6}\|\nabla u_t\|_{L^2}
       +\big(\|u\|_{L^6}\|\nabla u\|_{L^6}^2
                    +\|u\|_{L^\infty}^2\|\nabla^2u\|_{L^2}\big)\|u_t\|_{L^2} \nonumber\\
 \leq&\, \frac14\|\nabla u_t\|_{L^2}^2
       +C\|\nabla u\|_{L^2}^4\|\nabla^2u\|_{L^2}^2
       +C\|\nabla u\|_{L^2}\|\nabla^2u\|_{L^2}^2\|\sqrt\rho\,u_t\|_{L^2} \nonumber\\
 \leq&\,\frac14\|\nabla u_t\|_{L^2}^2
       +C\|\nabla^2u\|_{L^2}^2\|\sqrt\rho u_t\|_{L^2}^2
       +C\|\nabla u\|_{L^2}^2\|\nabla^2u\|_{L^2}^2.    
\end{align}

As for the terms $\mathcal{I}_4$ and $\mathcal{I}_5$, by utilizing Lemma \ref{L2.1} and Young's inequality, we   derive that
\begin{align}\label{G3.37}
\mathcal{I}_4+\mathcal{I}_5\lesssim &\, \|\nabla u_t\|_{L^2}\|\{\mathbf{I}-\mathbf{P}\}f\|_{\nu}+  \|u_t\|_{L^2}(\|b-u\|_{L^2}+\|a\|_{L^3}\|u\|_{L^6})  \nonumber\\
\leq&\, \frac{1}{4}\big(\|  u_t\|_{L^2}^2 +\|\nabla u_t\|_{L^2}^2\big)+C\|\{\mathbf{I}-\mathbf{P}\}f\|_{\nu}^2+C \|f\|_{L_{\xi}^2(H^2)}^2\|\nabla u\|_{L^2}^2+C\|b-u\|_{L^2}^2.
\end{align}
For the remaining term $\mathcal{I}_{6}$, thanks to \eqref{I4}$_3$ and \eqref{G3.17}$_1$, and integration by parts, we obtain   
\begin{align}\label{G3.38}
 \mathcal{I}_{6}\lesssim&\,    \big(\|b-u\|_{L^3}\|\nabla u\|_{L^2}
 +\|b-u\|_{L^6}\|u\|_{L^3}\big)\|\nabla u_t\|_{L^2} \nonumber\\
 \leq&\,  \frac18\|\nabla u_t\|_2^2
       +C\|u\|_{H^1}^2\|b-u\|_{H^1}^2.
\end{align}
The embedding $H^2(\mathbb R^3)\hookrightarrow L^\infty(\mathbb R^3)$ and the smallness of $E_0$ imply $1+a\geq \frac{1}{2}$.
Putting the estimates \eqref{G3.35}--\eqref{G3.38} into \eqref{G3.34} yields
\begin{align*} 
\frac{\rm d}{{\rm d}t}\|\sqrt{\rho} u_t\|_{L^2}^2
       +\frac12 \|  u_t\|_{H^1}^2 
    \lesssim &\, \|\nabla u\|_{H^1}^2\|\sqrt{\rho} u_t\|_{L^2}^2 +\|\{\mathbf{I}-\mathbf{P}\}f\|_{\nu}^2+\|b-u\|_{L^2}^2\nonumber\\
 & +\|u\|_{H^1}^2\|b-u\|_{H^1}^2 +\|f\|_{L_{\xi}^2(H^2)}^2\|\nabla u\|_{L^2}^2+ \|\nabla u\|_{L^2}^2\|\nabla^2u\|_{L^2}^2,    
\end{align*}
which  leads to
\begin{align}\label{G3.39}
 &\frac{\rm d}{{\rm d}t}\big(\sigma(t)  \|\sqrt{\rho} u_t\|_{L^2}^2   \big) +\frac{\sigma(t)}{2}  \| u_t\|_{H^1}^2\nonumber\\
&\quad \lesssim  \|\nabla u\|_{H^1}^2\big(\sigma(t)  \|\sqrt{\rho} u_t\|_{L^2}^2   \big)+\|\sqrt{\rho} u_t\|_{L^2}^2+\sigma(t) \big(\|\{\mathbf{I}-\mathbf{P}\}f\|_{\nu}^2+  \|b-u\|_{H^1}^2\big) \nonumber\\
 &\quad\quad+\sigma(t)\big( \|u\|_{H^1}^2\|b-u\|_{H^1}^2+\|f\|_{L_{\xi}^2(H^2)}^2\|\nabla u\|_{L^2}^2+ \|\nabla u\|_{L^2}^2\|\nabla^2u\|_{L^2}^2    \big)
\end{align}
With aid of \eqref{G3.26}--\eqref{G3.27} and Gr\"{o}nwall's inequality, we further have
\begin{align}\label{G3.40}
\sup_{t\in[0,T]}\sigma(t)
        \|\sqrt \rho u_t\|_{L^2}^2 
   +\int_0^T \sigma(t)\| u_t\|_{H^1}^2\,{\rm d}t\lesssim&\, \big [B_0(T)+E_0(B_0(T)+B_1(T))\big ] e^{C\int_0^T \|\nabla u\|_{H^1}^2{\rm d} t}   \nonumber\\
   \lesssim&\, E_0e^{CE_0}\lesssim E_0.
\end{align}
It follows from \eqref{G1.6}, \eqref{G3.26}, \eqref{G3.27} and \eqref{G3.12} that
\begin{align*}
 \|\nabla^2u\|_{L^2}^2+\|\nabla P\|_{L^2}^2 \lesssim&\,  \|b-u\|_{L^2}^2 
       +\|f\|_{L_{\xi}^2(H^2)}^2 \|\nabla u\|_{L^2}^2 
       +\|u\|_{H^1} ^2\|\nabla^2u\|_{L^2}^2\nonumber\\
       \lesssim&\, B_0(T)+\varepsilon_0 \|\nabla^2 u\|_{L^2}^2,
\end{align*}
which together with smallness of $\varepsilon_0$ gives
\begin{align}\label{G3.41}
\sup_{t\in[0,T]}\sigma(t)
       \big( \|\nabla^2u\|_{L^2}^2+\|\nabla P\|_{L^2}^2\big)\lesssim E_0 .   
\end{align}
Combining \eqref{G3.40} and \eqref{G3.41},   we obtain \eqref{G3.31}.
Thus, we complete the proof of \eqref{G3.31}. 
\end{proof}

\subsection{Global existence of the solution}
The purpose of this subsection is to present the proof of the existence part of Theorem \ref{T1.1}.

\begin{proof}[Proof to the existence part of Theorem \ref{T1.1}]
Following the approximation argument in \cite[Section 2.1--2.2]{PZZ-CPDE-2013},   let $j_{\varepsilon}$ be the standard Friedrich's mollifier, and define
\begin{align*}
  \rho_0^\varepsilon(x)=j_\varepsilon*\rho_0(x),\qquad
 u_0^\varepsilon(x)=j_\varepsilon*u_0(x),\qquad
 f_0^\varepsilon(x,\xi)=j_\epsilon* f_0(x,\xi).   
\end{align*}
And we choose $\varepsilon$  sufficiently small, such that
\begin{align*}
 \frac{c_0}{2}\leq \rho^\varepsilon(x)\leq 2C_0,\quad\text{for}\quad x\in \mathbb R^3.   
\end{align*}
Moreover, we have ${\rm div}\,u_0^\varepsilon=0$, $M+\sqrt{M}f_0^\varepsilon\geq0$ and
\begin{align*}
  \|u_0^\varepsilon\|_{H^1}^2
 +\|f_0^\varepsilon\|_{L_{\xi}^2(H^2)}^2
 \le \|u_0\|_{H^1}^2+\|f_0\|_{L_{\xi}^2(H^2)}^2.   
\end{align*}

We adopt the standard local approximation construction introduced in \cite{CDM-krm-2011, PZZ-CPDE-2013}. Propositions \ref{Prop3.1} and \ref{Prop3.2} yield bounds that are independent of $\varepsilon$ and $T$, and preserve the smallness condition required for the continuity argument. The Lipschitz estimate \eqref{G4.3} in Lemma \ref{L4.1}, which follows from these bounds, provides the global extension of the approximate solutions.
Passing to the limit by using the compactness argument in \cite{PZZ-CPDE-2013}, together with the \textit{a priori} estimates in Propositions \ref{Prop3.1} and \ref{Prop3.2}, yields a global strong solution $(\rho, u, f)$. By invoking the maximum principle, we obtain $F = M + \sqrt{M}\,f \ge 0$; see \cite{Gy-IUMJ-2004,CDM-krm-2011}. The uniqueness of the solution will be proved in the next section.
\end{proof}

\section{Uniqueness of the solution}
In this section, we prove the uniqueness part of Theorem \ref{T1.1}. To start with, we first establish the additional regularity properties of the solutions that are required for the uniqueness proof.

\subsection{More regularity of the solutions}

\begin{lem}\label{L4.1} 
Let $(\rho, u,P,f)$ be the global solution of \eqref{I4}  obtained in Theorem \ref{T1.1}. Then for any $T\in \mathbb R^+$, one has
\begin{align}\label{G4.1}
\int_0^T \sigma(t)\big(\|\nabla^2u\|_{L^6}^2+\|\nabla P\|_{L^6}^2\big)\,{\rm d}t \lesssim&\, E_0,    \\ \label{G4.2}
\int_0^T  \sqrt{\sigma  (t)}\|\nabla u\|_{L^\infty}^2\,{\rm d}t\lesssim&\, E_0,\\ \label{G4.3}
\int_0^T\|\nabla u\|_{L^\infty}\,{\rm d}t\lesssim&\,  E_0^\frac{1}{2}\max\{T^{\frac{1}{4}},T^\frac{1}{2}\}, 
\end{align}
where $E_0$ is given by  \eqref{G1.6}.
\end{lem}

\begin{proof}

For the equation \eqref{NJKG3.12}, we use the Stokes estimate \eqref{G2.3} with $p=6$ to obtain
\begin{align*}
 \|\nabla^2u\|_{L^6}+\|\nabla P\|_{L^6}
 \lesssim&\,  \|u_t\|_{L^6}+\|u\|_{L^\infty}\|\nabla u\|_{L^6}+\|b-u-au\|_{L^6} \nonumber\\
 \lesssim&\, \|\nabla u_t\|_{L^2}
  +\|\nabla u\|_{L^2}^{\frac{1}{2}}\|\nabla^2u\|_{L^2}^{\frac{3}{2}}
    +\|\nabla (b-u)\|_{L^2}+\|f\|_{L_{\xi}^2(H^2)}\|\nabla u\|_{L^2}, 
\end{align*}
which together with \eqref{G3.40} gives rise to
\begin{align}\label{G4.4}
\int_0^T\sigma(t) \big( \|\nabla^2 u\|_{L^6}^2+\|\nabla P\|_{L^6}^2  \big) \,{\rm d}t\lesssim &\,  \int_0^T\sigma(t)\|\nabla u_t\|_{L^2}^2\,{\rm d}t+  \|\nabla u\|_{L_T^\infty L^2}
       \|\sqrt{\sigma(t)} \nabla^2u\|_{L_T^\infty L^2}
       \int_0^T\|\nabla^2u\|_2^2\,{\rm d}t  \nonumber\\
    &+B_1(T)+E_0 B_0(T) \nonumber\\
    \lesssim &\, E_0.
\end{align}
This proves \eqref{G4.1}.
By using the  Gagliardo–Nirenberg and H\"{o}lder's inequalities, \eqref{G3.27} and \eqref{G4.4}, we have
\begin{align} \label{G4.5}
 \int_0^T\sqrt{\sigma(t)}
       \|\nabla u\|_{L^\infty}^2\,{\rm d}t \lesssim  \bigg(\int_0^T\|\nabla^2u\|_{L^2}^2\,{\rm d}t\bigg)^{\frac{1}{2}}
       \bigg(\int_0^T\sigma(t)\|\nabla^2u\|_{L^6}^2\,{\rm d}t\bigg)^{\frac{1}{2}}
       \lesssim E_0,    
\end{align}
which proves \eqref{G4.2}.

Finally, by leveraging H\"{o}lder’s inequality and \eqref{G4.5}, one obtains  
\begin{align*}
\int_0^T\|\nabla u\|_{L^\infty}\,{\rm d}t
\lesssim&\, \bigg(\int_0^T \frac{1}{\sqrt{\sigma(t)}}\,{\rm d}t\bigg)^{\frac{1}{2}}
       \bigg(\int_0^T\sqrt{\sigma(t)} \|\nabla u\|_\infty^2\,{\rm d }t\bigg)^{\frac{1}{2}}\\
 \lesssim&\,E_0^\frac{1}{2} \max\{T^{\frac{1}{4}},T^{\frac{1}{2}}\},    
\end{align*}
which proves \eqref{G4.3}. The proof of Lemma \ref{L4.1} is complete.
\end{proof}

\subsection{Lagrangian Formulation}
Motivated by \cite{DM-CPAM-2012,DM-ARMA-2013}, we use a Lagrangian approach to prove the uniqueness of the
solutions. Let $(\rho, u, P, f)$ be the solution of system \eqref{I4} obtained in Theorem \ref{T1.1}. Based on the estimates \eqref{G4.1}--\eqref{G4.3} in Lemma \ref{L4.1}, we  define the trajectory $X(t, y)$ associated with the velocity field $u(t, x)$ by  
\begin{align*}
 \partial_tX(t,y)=u(t,X(t,y)),\qquad X(0,y)=y,   
\end{align*}
which leads to
\begin{align}\label{NJKG4.6}
  x=X(t,y)=y+\int_0^t u(s,X(s,y))\,{\rm d}s,   
\end{align}
for the Eulerian position $x$ and the Lagrangian coordinate $y$.
Moreover, from \eqref{G4.3}, 
we can choose $T$ sufficiently small  such
that
\begin{align}\label{G4.6}
\int_0^T\|\nabla u\|_{L^\infty}\,{\rm d}t \leq \frac{1}{2}. 
\end{align}

For any $t\leq T$, we denote the inverse of $X(t,\cdot)$ by
$Y(t,\cdot)$.  Let $v(t,y):=u(t,x)=u(t,X(t,y))$,   we have
\begin{align*}
  \partial_t v(t,y)
 =&\,\partial_tu(t,x)+u(t,x)\cdot\nabla u(t,x),\\
 \partial_{x_i}u_j(t,x)
 =&\,\sum_{k=1}^3\partial_{y_k}v_j(t,y)\,
  \partial_{x_i}Y_k(t,x),      
\end{align*}
for $1\leq i,j\leq 3$.
Let
\begin{align*}
 A(t,y):=(\nabla_yX(t,y))^{-1}=(\nabla_xY)(t,x),    
\end{align*}
where $(\nabla_yX)_{jk}=\partial_{y_k}X_j$ and $A^t$ denotes
the transpose matrix of $A$.
From the chain rule, we get
\begin{align*}
\nabla_xu_j(t,x) =A^t(t,y)\nabla_yv_j(t,y),
                          \qquad
 ({\rm div}_xu)(t,x)
       ={\rm div}_y(Av)(t,y).    
\end{align*}
for $j=1,2,3$. In particular, 
\begin{align*}
 {\rm div}_y(A\,\cdot)=(A^t\nabla_y)\cdot.    
\end{align*}

As in \cite{DM-ARMA-2013}, we introduce 
\begin{align*}
  \nabla_u:=A^t\nabla_y,\qquad
  {\rm div}_u:={\rm div}_y(A\,\cdot),\qquad
 \Delta_u:={\rm div}_u\nabla_u,   
\end{align*}
and set
\begin{align*}
\eta(t,y):=\rho(t,X(t,y)),\qquad
 \Pi(t,y):=P(t,X(t,y)).    
\end{align*}
Then, we derive the following system associated with the solution $(\eta, v, \Pi)$:
\begin{equation}\label{G4.7}
 \left\{
 \begin{aligned}
 &\partial_t\eta=0,\\
 &\eta\partial_t v-\Delta_u v+\nabla_u\Pi
       =(b-u-au)(t,X(t,y)),\\
 &{\rm div}_u v=0,\\
 &(\eta,v)|_{t=0}=(\rho_0,u_0),
 \end{aligned}\right.
\end{equation}
which is  the Lagrangian formulation of \eqref{I4}.

We now transfer the regularity estimates from Eulerian to Lagrangian coordinates as follows.

\begin{lem}\label{L4.2}
Let $(\rho, u,P,f)$ be the global solution of \eqref{I4}  obtained in Theorem \ref{T1.1} and $(\eta,v,\Pi )$ given by \eqref{G4.7}.
Then for any $t\leq T$ determined by \eqref{G4.6}, one has
\begin{align}\label{G4.8}
 \int_0^t s^{\frac{1}{2}}
       \big (\|\partial_sv(s)\|_{L^3}^2
             +\|\nabla_y^2v(s)\|_{L^3}^2
             +\|\nabla_y\Pi(s)\|_{L^3}^2\big)\,{\rm d}s
       \lesssim&\, E_0,\\ \label{G4.9}
 \sup_{0\le s\le t}\|\nabla_yA(s)\|_{L^3}
       +\int_0^t\|\nabla_yv(s)\|_{L^\infty}\,{\rm d}s
       \lesssim&\, E_0^{\frac{1}{2}}t^{\frac{1}{4}},\\ \label{G4.10}
 \int_0^t s^{\frac{1}{2}}\|\nabla_yv(s)\|_{L^\infty}^2\,{\rm d}s
       \lesssim&\, E_0.    
\end{align}
\end{lem}

\begin{proof}
It follows from \eqref{NJKG4.6} and \eqref{G4.6} that
\begin{align}\label{G4.11}
  \max\big \{\|\nabla_yX(s)\|_{L^\infty},\|A(s)\|_{L^\infty}\big \}
 \lesssim e^{ \int_0^s\|\nabla u\|_{L^\infty}\,{\rm d}\tau }
 \lesssim e^{\frac{1}{2}}.   
\end{align}
Since $v(s,y) = u(s, X(s,y))$, applying the chain rule yields  
\begin{align*}
 \nabla_yv_j(s,y)
 =\big (\nabla_yX(s,y)\big )^t
       \nabla_xu_j(s,X(s,y)),  
\end{align*}
for $j=1,2,3$, which together with \eqref{G4.2}--\eqref{G4.3} yields
\begin{align}\label{G4.12}
 \int_0^t\|\nabla_yv\|_{L^\infty}\,{\rm d}s
 \lesssim \int_0^t\|\nabla_xu\|_{L^\infty}\,{\rm d}s
       \lesssim E_0^{\frac{1}{2}}t^{\frac{1}{4}},
\end{align}
 and
\begin{align*}
    \int_0^t s^{\frac{1}{2}}\|\nabla_yv\|_{L^\infty}^2\,{\rm d}s
  \lesssim\int_0^t s^{\frac{1}{2}}\|\nabla_xu\|_{L^\infty}^2\,{\rm d}s \lesssim E_0.     
 \end{align*}
Thus, \eqref{G4.10} follows. 
On the other hand, we deduce from  \eqref{G3.27}, \eqref{G4.1} and  \eqref{NJKG4.6} that
\begin{align}\label{G4.14}
\sup_{0\le s\le t}\|\nabla_y^2X(s)\|_{L^3}
 \lesssim&\, e^{ \int_0^s\|\nabla u\|_{L^\infty}\,{\rm d}\tau} \int_0^t\|\nabla^2u\|_{L^3}\,{\rm d}s  \nonumber\\
 \lesssim&\, t^{\frac{1}{4}}
       \bigg(\int_0^t\|\nabla_x^2u\|_{L^2}^2\,{\rm d}s\bigg)^{\frac{1}{4}}
       \bigg(\int_0^t s\|\nabla_x^2u\|_{L^6}^2\,{\rm d}s\bigg)^{\frac{1}{4}} \nonumber\\
 \lesssim&\, E_0^{\frac{1}{2}}t^{\frac{1}{4}}.    
\end{align}
Combining \eqref{G4.12} and \eqref{G4.14}, we obtain \eqref{G4.9}.

Finally, we estimate the following weighted $L^3$ norms of $\nabla_y\Pi$, $\nabla_y^2v$, and $\partial_t v$.
Notice that $\det\nabla_yX=1$ and
\begin{align*}
 \nabla_y\Pi(s,y)
 =\big (\nabla_yX(s,y)\big )^t
       \nabla_xP(s,X(s,y)).    
\end{align*}
By using interpolation inequality, \eqref{G3.27} and \eqref{G4.1}, we derive that
\begin{align}\label{G4.15}
 \int_0^t s^{\frac{1}{2}}\|\nabla_y\Pi\|_{L^3}^2\,{\rm d}s
 \lesssim&\,\int_0^t s^{\frac{1}{2}}
       \|\nabla P\|_{L^2}\|\nabla P\|_{L^6}\,{\rm d}s \nonumber\\
 \lesssim&\,
       \bigg(\int_0^t\|\nabla P\|_{L^2}^2\,{\rm d}s\bigg)^{\frac{1}{2}}
       \bigg(\int_0^t s\|\nabla P\|_{L^6}^2\,{\rm d}s\bigg)^{\frac{
       1}{2}} \nonumber\\
 \lesssim&\, E_0.    
\end{align}
Differentiating $v_j(s,y)=u_j(s,X(s,y))$ once more in $y$ yields
\begin{align*}
  \|\nabla_y^2v\|_{L^3}
 \lesssim\|\nabla ^2u\|_{L^3}
       +\|\nabla u\|_{L^\infty}\|\nabla_y^2X\|_{L^3},   
\end{align*}
which leads to
\begin{align}\label{G4.16}
 \int_0^t s^{\frac{1}{2}}\|\nabla_y^2v\|_{L^3}^2\,{\rm d}s
 \lesssim&\,
       \bigg(\int_0^t\|\nabla^2u\|_{L^2}^2\,{\rm d}s\bigg)^{\frac{1}{2}}
       \bigg(\int_0^t s\|\nabla^2u\|_{L^6}^2\,{\rm d}s\bigg)^{\frac{1}{2}} \nonumber\\
 &+    \sup_{0\le s\le t}\|\nabla_y^2X(s)\|_{L^3}^2
       \int_0^t s^{\frac{1}{2}}\|\nabla u\|_{L^\infty}^2\,{\rm d}s \nonumber\\
 \lesssim&\, E_0+E_0^2t^{\frac{1}{2}}.    
\end{align}
Since
\begin{align*}
\partial_sv(s,y)
 =u_s(s,X(s,y))
  +u(s,X(s,y))\cdot\nabla u(s,X(s,y)),    
\end{align*}
through direct calculation, we have
\begin{align}\label{G4.17}
 \int_0^t s^{\frac{1}{2}}\|\partial_sv\|_{L^3}^2\,{\rm d}s
 \lesssim&\,
       \bigg(\int_0^t\|u_s\|_{L^2}^2\,{\rm d}s\bigg)^{\frac{1}{2}}
      \bigg(\int_0^t s\|\nabla u_s\|_{L^2}^2\,{\rm d}s\bigg)^{\frac{1}{2}}\nonumber\\
 & + \sup_{0\le s\le t}\|\nabla u(s)\|_{L^2}^2
       \int_0^t s^{\frac{1}{2}}\|\nabla ^2u\|_{L^2}^2\,{\rm d}s\nonumber\\
 \lesssim&\, E_0+E_0^2t^{\frac{1}{2}}.    
\end{align}
Combining the estimates \eqref{G4.15}--\eqref{G4.17}, we  prove \eqref{G4.8} by utilizing the smallness  of $E_0$ and   $t\leq T$.
Thus, we complete  the proof of Lemma \ref{L4.2}.
\end{proof}

\subsection{The proof of the uniqueness}
In this subsection, we provide the proof of the uniqueness part of Theorem \ref{T1.1}. We first recall the following lemma from \cite{DM-ARMA-2013}.
\begin{lem}\label{L4.3}
Let $\eta\in L^\infty(\mathbb R^3) $, be a time independent positive function, and be bounded away from zero. Let $\mathbb R$ satisfy $R_{t}\in L^2((0,T)\times \mathbb R^2)$ and $\nabla{\rm div}\, R\in L^2((0,T)\times \mathbb R^2)$. Then
the following system
\begin{equation*} 
 \left\{
 \begin{aligned}
 &\eta\partial_t v-\Delta  v+\nabla \Pi
       =H, \quad (t,x)\in (0,T)\times \mathbb R^3,\\
 &{\rm div}\,  v={\rm div}\,R,\\
 & v|_{t=0}=v_0,
 \end{aligned}\right.
\end{equation*}
has a unique solution $(v,\nabla \Pi)$ such that
\begin{align*}
  \|\nabla v\|_{L_T^\infty L^2}
       +\|(\partial_tv,\nabla^2v,\nabla\Pi)\|_{L_T^2L^2} 
 \le C\big (\|H\|_{L_T^2L^2}
       +\|\partial_tR\|_{L_T^2L^2}
       +\|\nabla\operatorname{div}R\|_{L_T^2L^2}\big ),    
\end{align*}
where $C$ depends on $\inf \eta$ and  $\sup \eta$ but independent of $T$.
\end{lem}

\begin{proof}[Proof to the uniqueness part of Theorem \ref{T1.1}]
Let $(\rho_i,u_i,P_i,f_i)$, $i=1,2$, be two solutions  of system \eqref{I4} obtained in Theorem \ref{T1.1}, and $(\eta_i,v_i,\Pi_{i})$, $i=1,2$, be determined by \eqref{G4.7}.  
We denote $A_{i} := A(u_i)$ for $i = 1, 2$, and define $\delta v := v_2 - v_1$, $\delta \Pi := \Pi_2 - \Pi_1$, and $\delta A := A_2 - A_1$. It then follows from \eqref{G4.7} that  
\begin{equation}\label{G4.18}
 \left\{
 \begin{aligned}
 &\rho_0\partial_t\delta v-\Delta_y\delta v
  +\nabla_y\delta\Pi=\delta F_1+\delta F_2+\delta G,\\
 & {\rm div}_y\delta v= {\rm div}_yR,\\
 &\delta v|_{t=0}=0,
 \end{aligned}\right.
\end{equation}
where
\begin{align*}
 \delta F_1:=&\,({\bf I}-A_2^t)\nabla_y\delta\Pi
                     -\delta A^t\nabla_y\Pi_1,\\
 \delta F_2:=&\,\operatorname{div}_y
       \big((A_2A_2^t-{\bf I})\nabla_y\delta v
          +(A_2A_2^t-A_1A_1^t)\nabla_yv_1\big),\\
 R:=&\,({\bf I}-A_2)\delta v-\delta A\,v_1,\\
 \delta G(t,y):=&\,(b_2-u_2-a_2u_2)(t,X_2(t,y)) -(b_1-u_1-a_1u_1)(t,X_1(t,y)).    
\end{align*}
In addition, from \eqref{G3.26}, \eqref{G3.27}, and \eqref{G3.31}, we also have
\begin{align*}
  v_i\in L_T^\infty H^1,\qquad
 (\partial_tv_i,\nabla_y^2v_i,\nabla_y\Pi_i)\in L_T^2L^2.   
\end{align*}

We define the difference $\delta E(t)$ by
\begin{align}\label{Defn-E}
 \delta E(t):=\|\nabla_y\delta v\|_{L_t^\infty L^2} +\|(\partial_t\delta v,\nabla_y^2\delta v,    \nabla_y\delta\Pi)\|_{L_t^2L^2}.    
\end{align}
Applying Lemma \ref{L4.3} to \eqref{G4.18}, we directly have
\begin{align*}
 \delta E(t)\lesssim  \|\delta F_1\|_{L_t^2L^2}
       +\|\delta F_2\|_{L_t^2L^2}
       +\|\nabla_y\operatorname{div}_yR\|_{L_t^2L^2} +\|\partial_tR\|_{L_t^2L^2}
       +\|\delta G\|_{L_t^2L^2}.
\end{align*} 
We will prove that
\begin{align}\label{G4.19}
&\|\delta F_1\|_{L_t^2L^2}+\|\delta F_2\|_{L_t^2L^2}
       +\|\nabla_y\operatorname{div}_yR\|_{L_t^2L^2} +\|\partial_tR\|_{L_t^2L^2}+\|\delta G\|_{L_t^2L^2}\nonumber\\
 &\quad\lesssim \varepsilon(t)\delta E(t).    
\end{align}
where $\varepsilon(t):=E_0^{\frac{1}{2}}t^{\frac{1}{4}}
 +(1+E_0^{\frac{1}{2}})t$.
Note that $\varepsilon(t)\rightarrow 0$  as $t\rightarrow 0$, from which we deduce from \eqref{G4.19} that
\begin{align*} \delta E(t)\lesssim  \varepsilon(t)\delta E(t), \end{align*}
which ensures the uniqueness of the solutions established in Theorem \ref{T1.1} on a sufficiently small time interval $[0,T_1]$. The uniqueness over the time   $[0,\infty)$ can be derived through a bootstrap argument.
\end{proof}

Next, we proceed to the proof of  \eqref{G4.19}.
\begin{proof}[Proof of \eqref{G4.19}]
With the help of \eqref{G4.6}, we can choose the time $T$ to be sufficiently small such that
\begin{align*}
 \int_0^T\|\nabla_yv_i\|_{L^\infty}\,{\rm d}s\leq\frac12,    
\end{align*}
for $i=1,2$. Hence, through direct   computation, we have  
\begin{align*}
  \|\nabla_yX_i-{\bf I}\|_{L_T^\infty L^\infty}\le\frac12,
 \quad  \text{and}\quad \|A_i\|_{L_T^\infty L^\infty}\le2.   
\end{align*}
Notice that
\begin{align*}
  \nabla_y\delta X(s)=\int_0^s\nabla_y\delta v(\tau)\,{\rm d}\tau,
 \quad \text{and}\quad\delta A=-A_2(\nabla_y\delta X)A_1,   
\end{align*}
we deduce from \eqref{G4.9} that
\begin{equation} \label{G4.20}
 \left\{
 \begin{aligned}
 &\|{\bf I}-A_i(s)\|_{L^\infty}+\|\nabla_yA_i(s)\|_{L^3}
       \lesssim  E_0^{\frac{1}{2}}s^{\frac{1}{4}},\\
&  \|\delta A(s)\|_{L^6}\lesssim  s^{\frac{1}{2}}\delta E(t),\\
 &  \|\delta A(s)\|_{L^3}\lesssim  s^{\frac{3}{4}}\delta E(t),\\
 &\|\nabla_y\delta A(s)\|_{L^2}
       \lesssim \big(s^{\frac{1}{2}}+E_0^{\frac{1}{2}}s^{\frac{3}{4}}\big)\delta E(t)
       \lesssim s^{\frac{1}{2}}\delta E(t),
 \end{aligned}\right.
\end{equation}
for $0<s\leq t$, where the last inequality used the smallness of $E_0$.

We first estimate $\delta F_1$. By using \eqref{G4.8} and \eqref{G4.20}, we have
\begin{align}\label{G4.21}
\|\delta F_1\|_{L_t^2L^2}
 \lesssim&\,\|{\bf I}-A_2\|_{L_t^\infty L^\infty}
 \|\nabla_y\delta\Pi\|_{L_t^2L^2} +\|s^{-\frac{1}{4}}\delta A\|_{L_t^\infty L^6} \|s^{\frac{1}{4}}\nabla_y\Pi_1\|_{L_t^2L^3}\nonumber\\
 \lesssim&\, E_0^{\frac{1}{2}}t^{\frac{1}{4}}\delta E(t).    
\end{align}
To estimate $\nabla_y{\rm div}_yR$, motivated by \cite{Danchin-2014-AIF}, we rewrite ${\rm div}_{y} R$ by
\begin{align*}
 {\rm div}_yR
 =\sum_{j,k=1}^3\big[
       ({\bf I}-A_2)_{jk}\partial_{y_j}\delta v_k
       -(\delta A)_{jk}\partial_{y_j}(v_1)_k\big].   
\end{align*}
Then, by utilizing the estimates \eqref{G4.8}--\eqref{G4.10} gives 
\begin{align}\label{G4.22}
 \|\nabla_y {\rm div}_yR\|_{L_t^2L^2}\lesssim&\,\big(\|{\bf I}-A_2\|_{L_t^\infty L^\infty}+\|\nabla_yA_2\|_{L_t^\infty L^3}\big )
   \|\nabla_y^2\delta v\|_{L_t^2L^2} +\|s^{-\frac{1}{4}}\nabla_y\delta A\|_{L_t^\infty L^2}  \|s^{\frac{1}{4}}\nabla_yv_1\|_{L_t^2L^\infty} \nonumber\\
 & +\|s^{-\frac{1}{4}}\delta A\|_{L_t^\infty L^6} \|s^{\frac{1}{4}}\nabla_y^2v_1\|_{L_t^2L^3} \nonumber\\
 \lesssim&\, E_0^{\frac{1}{2}}t^{\frac{1}{4}}\delta E(t).    
\end{align}
For the estimate of $\delta F_2$, by using  
the identity
$A_2A_2^t-A_1A_1^t=\delta A\,A_2^t+A_1\delta A^t$ and the estimates 
\eqref{G4.8}--\eqref{G4.10}, we arrive at
\begin{align}\label{G4.23}
 \|\delta F_2\|_{L_t^2L^2}
 \lesssim&\, E_0^{\frac{1}{2}}t^{\frac{1}{4}}\delta E(t) +\|s^{-\frac{1}{4}}\delta A\|_{L_t^\infty L^6}\sum_{i=1}^2\|\nabla_yA_i\|_{L_t^\infty L^3}
\|s^{\frac{1}{4}}\nabla_yv_1\|_{L_t^2L^\infty}\nonumber\\
 \lesssim&\,\big (E_0^{\frac{1}{2}}t^{\frac{1}{4}}+E_0t^{\frac{1}{2}}\big )\delta E(t)\nonumber\\
       \lesssim&\,  E_0^{\frac{1}{2}}t^{\frac{1}{4}}\delta E(t).    
\end{align}

Next, we estimate $\partial_t R$. From Lemma \ref{L2.1}, \eqref{G3.27}, and \eqref{G3.31}, we have  
\begin{align*}
\int_0^t\big(\|u_i\|_{L^\infty}^2
                    +\|\nabla u_i\|_{L^3}^2\big)\,{\rm d}s
 \lesssim&\,\sup_{0\le s\le t}\|\nabla u_i(s)\|_{L^2}
                 \int_0^t\|\nabla ^2u_i\|_{L^2}\,{\rm d}s\\
 \lesssim&\, E_0t^{\frac{1}{2}},
\end{align*}
which  together with $\det\nabla_yX_i=1$ gives rise to 
\begin{align}\label{G4.24}
\|(u_i,v_i)\|_{L_t^2L^\infty}
  +\|(\nabla_x u_i,\nabla_yv_i)\|_{L_t^2L^3}
       \lesssim E_0^{\frac{1}{2}}t^{\frac{1}{4}}.   
\end{align}
Making use of \eqref{G4.8}, \eqref{G4.9}, \eqref{G4.10}, \eqref{G4.20} and \eqref{G4.24}, we compute that
\begin{align}\label{G4.25}
  \|\partial_tR\|_{L_t^2L^2}
 \lesssim&\, \|{\bf I}-A_2\|_{L_t^\infty L^\infty}
 \|\partial_t\delta v\|_{L_t^2L^2} +\|\nabla_yv_2\|_{L_t^2L^3}
 \|\delta v\|_{L_t^\infty L^6} +\|s^{-\frac{1}{4}}\delta A\|_{L_t^\infty L^6}   \|s^{\frac{1}{4}}\partial_tv_1\|_{L_t^2L^3}\nonumber\\
 & +\|\nabla_y\delta v\|_{L_t^\infty L^2} \|v_1\|_{L_t^2L^\infty} +\|s^{-\frac{1}{4}}\delta A\|_{L_t^\infty L^3}  \|s^{\frac{1}{4}}\nabla_yv_1\|_{L_t^2L^\infty}  \|v_1\|_{L_t^\infty L^6}\nonumber\\
 \lesssim&\,\big(E_0^{\frac{1}{2}}t^{\frac{1}{4}}+E_0t^{\frac{1}{2}}\big )\delta E(t) \nonumber\\
 \lesssim&\, E_0^{\frac{1}{2}}t^{\frac{1}{4}}\delta E(t).   
\end{align}

Finally, we estimate the remaining $\delta G$. Define $\delta u=u_2-u_1$ and $\delta f=f_2-f_1$. Applying the basic $L^2$ energy method to \eqref{I4}$_4$, we derive that

\begin{align*}
 &\frac12\frac{\rm d}{{\rm d}s}\|\delta f\|_{L_\xi^2(L^2)}^2
   +\Big\|\nabla_\xi\delta f+\frac{\xi}{2}\delta f
     \Big\|_{L_\xi^2(L^2)}^2\\
 &\quad=\iint_{\mathbb{R^3}\times\mathbb{R}^3}
   \big[u_2\delta f+\delta u(f_1+\sqrt M)\big]\cdot
   \Big(\nabla_\xi\delta f+\frac{\xi}{2}\delta f\Big)
   \,{\rm d}\xi\,{\rm d}x\\
 &\quad\quad\le\frac12
   \Big\|\nabla_\xi\delta f+\frac{\xi}{2}\delta f
     \Big\|_{L_\xi^2(L^2)}^2
   +C\|u_2\|_{L^\infty}^2
        \|\delta f\|_{L_\xi^2(L^2)}^2
   +C(1+E_0)\|\delta u\|_{L^2}^2.
\end{align*}
By using Gr\"{o}nwall's inequality, we further have
\begin{align}\label{G4.26}
  \|\delta f\|_{L_t^\infty L_\xi^2(L^2)}
 \lesssim e^{\int_0^t\|u_2\|_{L^\infty}^2\,{\rm d}s } \big(1+E_0^{\frac{1}{2}}\big)t\,\delta E(t)\lesssim \big(1+E_0^{\frac{1}{2}}\big)t\,\delta E(t).   
\end{align}
From \eqref{G4.26}, it follows that
\begin{align}\label{G4.27}
 \sup_{0\le s\le t}
   \|(a_2,b_2)(s,X_2(s,\cdot))-(a_1,b_1)(s,X_1(s,\cdot))\|_{L^2} \lesssim&\,\|\delta f\|_{L_t^\infty L_\xi^2(L^2)} +E_0^{\frac{1}{2}}\|\delta X\|_{L_t^\infty L^6} \nonumber\\
  \lesssim&\,(1+E_0^{\frac{1}{2}})t\,\delta E(t),    
\end{align}
where we used $\delta X(s)=\int_0^s \delta v(\tau)\,{\rm d}\tau$.

Since 
\begin{align*}
  \delta G(s,y)=&\,b_2(s,X_2(s,y))-b_1(s,X_1(s,y)) -\big [1+a_2(s,X_2(s,y))\big ]\delta v(s,y)\\
 &-\big [a_2(s,X_2(s,y))-a_1(s,X_1(s,y))\big ]v_1(s,y),   
\end{align*}
by employing \eqref{G4.24}, \eqref{G4.26} and \eqref{G4.27},  we end up with
\begin{align}\label{G4.28}
\|\delta G\|_{L_t^2L^2}
 \lesssim&\,
   (1+E_0^{\frac{1}{2}})\|\delta v\|_{L_t^2L^2} +
   \big(t^{\frac{1}{2}}+\|v_1\|_{L_t^2L^\infty}\big)
   \big(
     \|\delta f\|_{L_t^\infty L_\xi^2(L^2)}
     +E_0^{\frac{1}{2}}\|\delta X\|_{L_t^\infty L^6}
   \big)\nonumber\\
 \lesssim&\,
   \big(1+E_0^{\frac{1}{2}}\big)t
   \big(1+t^{\frac{1}{2}}+E_0^{\frac{1}{2}}t^{\frac{1}{4}}\big)\delta E(t) \nonumber\\
 \lesssim&\,(1+E_0^{\frac{1}{2}})t\,\delta E(t).    
\end{align}
Collecting the estimates \eqref{G4.21}, \eqref{G4.22}, \eqref{G4.23}, \eqref{G4.25} and \eqref{G4.28}, we complete the proof of \eqref{G4.19}.
\end{proof}

\bigskip 
\noindent{\bf Acknowledgements:}
The author sincerely thanks Professor Renjun Duan for his helpful discussions this year.

\vspace{2mm}

\noindent\textbf{Conflict of interest.} The author  do not have any possible conflicts of interest.

\vspace{2mm}

\noindent\textbf{Data availability statement.}
 Data sharing is not applicable to this article as no data sets were generated or analyzed during the current study.

\bibliographystyle{plain}

\end{document}